\documentclass[11pt]{amsart}

\usepackage[utf8]{inputenc}
\usepackage[T1]{fontenc}
\usepackage[english]{babel}
\usepackage{amsmath,amssymb,amsthm}
\usepackage{enumitem}
\usepackage[hidelinks]{hyperref}

\newtheorem{theorem}{Theorem}[section]
\newtheorem*{theoremA}{Theorem A}
\newtheorem{proposition}[theorem]{Proposition}
\newtheorem{lemma}[theorem]{Lemma}
\newtheorem{corollary}[theorem]{Corollary}
\theoremstyle{definition}

\theoremstyle{remark}
\newtheorem{remark}[theorem]{Remark}

\newcommand{\Aut}{\operatorname{Aut}}
\newcommand{\Inn}{\operatorname{Inn}}
\newcommand{\Out}{\operatorname{Out}}
\newcommand{\Ad}{\operatorname{Ad}}
\newcommand{\U}{\mathrm{U}}
\newcommand{\PU}{\mathrm{PU}}
\newcommand{\T}{\mathbb{T}}
\newcommand{\Z}{\mathbb{Z}}
\newcommand{\C}{\mathbb{C}}
\newcommand{\R}{\mathbb{R}}
\newcommand{\On}{\mathcal{O}}
\newcommand{\Part}{\mathcal{P}_3}
\newcommand{\cc}{c_3}

\title[The automorphism group of $\On_n$ remembers $n$]{The abstract automorphism group of the Cuntz algebra  $\On_n$ remembers  $n$}

\author{Valeriano Aiello} 
\address{Valeriano Aiello, Dipartimento di Matematica, Universit\`a di Roma La Sapienza, P.le Aldo Moro 5, 00185 Roma, Italy 
}
\email{valerianoaiello@gmail.com} 
\begin{document}

\begin{abstract}
We show that, for $2\le n,m\le\infty$, if the groups $\Aut(\On_n)$ and $\Aut(\On_m)$ of
$*$-automorphisms of the Cuntz algebras are isomorphic as abstract groups (with no continuity
assumption), then $n=m$. 
\end{abstract}

\maketitle

\section{Introduction}

The Cuntz algebras $\On_n$, $2\le n\le\infty$, are among the most studied simple C$^*$-algebras,
and their endomorphisms and automorphisms have been investigated from many different points of
view; we refer to the survey \cite{ACR21} for a broad overview. The algebra $\On_n$ itself
remembers $n$, for instance through its $K$-theory: $K_0(\On_n)\cong\Z/(n-1)$ for finite $n$
and $K_0(\On_\infty)\cong\Z$ \cite{Cu81}. It is natural to ask how much of this information
survives in the automorphism group $\Aut(\On_n)$ when it is regarded as an \emph{abstract}
group, that is, forgetting the topology of pointwise norm convergence.

If the topology is kept, much is already known. In the early 1980s Cuntz asked for the
computation of the homotopy groups of the automorphism groups of the Cuntz--Krieger
algebras $\On_A$ \cite{Da07}. Dadarlat answered this question for every Kirchberg
algebra, with the automorphism group endowed with the point-norm topology;
for a unital Kirchberg algebra $A$, the homotopy groups of $\Aut(A)$
are expressed in terms of the $KK$-theory of $A$ and of the unital map $\C\to A$
\cite[Corollary~5.10, p.~134]{Da07}. These groups provide $KK$-theoretic invariants of the
topological group $\Aut(A)$. Theorem~A below requires no continuity assumption at all.

Abstract rigidity results are known for unitary groups, rather than automorphism groups:
Al-Rawashdeh, Booth and Giordano showed that two unital Kirchberg algebras in the UCT class
are $*$-isomorphic if and only if their unitary groups are isomorphic as abstract groups
\cite{ARBG12}, and Giordano and Sierakowski proved the analogous statement for the groups of
invertible elements \cite{GS16}. In particular, $\U(\On_n)\cong\U(\On_m)$ forces $n=m$. These
results do not apply directly to $\Aut(\On_n)$: the group that can be recovered inside
$\Aut(\On_n)$ is $\Inn(\On_n)\cong\PU(\On_n)$, the quotient of $\U(\On_n)$ by its center.
Moreover, the argument given here is elementary and does not rely on the Kirchberg--Phillips
classification.

Questions of this kind are raised explicitly in \cite{ACR21}. Question~4.28 and the surrounding discussion list some basic problems on $\Aut(\On_2)$ and
$\Out(\On_2)$ as abstract groups: whether they are simple, perfect, ICC, and whether their
centers are trivial \cite[pp.~98--99]{ACR21}; the authors note that the same questions make
sense for $\On_n$.  

In this note we show that $\Aut(\On_n)$, as an abstract group, does remember $n$
(Theorem~A below). The key point is that the subgroup $\Inn(\On_n)$ of inner automorphisms can
be recognized inside $\Aut(\On_n)$ by purely group-theoretic means, and that $n$ can then be
read off from a conjugacy-class count in $\Inn(\On_n)$. This uses the simplicity of the
projective unitary group $\PU(\On_n)=\U(\On_n)/\T$, where $\T$ denotes the group of complex
numbers having unit absolute value, which is a consequence of a theorem of Chand and Robert
\cite{CR23}, combined with the fact that $\U(\On_n)$ is connected and perfect; we deduce the
latter from results of de la Harpe--Skandalis \cite{HS84} and of Robert \cite{Rob}. In
\cite[Remark~4.25]{ACR21} it is recalled that $\U(\On_2)/\T$ is topologically simple, a result
which is due to Elliott and Rørdam \cite[Theorem~2.4 and Remarks~2.6]{ER93};
Proposition~\ref{prop:PUsimple} is an abstract counterpart, valid for every $n$.

As a by-product we observe that $\Aut(\On_n)$ has trivial center for every $n$
(see Remark~\ref{rem:center}), which answers the corresponding part of
\cite[Question~4.28]{ACR21} for $\Aut$; this fact is elementary, and we include it only for
completeness. The same question for $\Out(\On_n)$, as well as the other parts of
\cite[Question~4.28]{ACR21}, are not addressed here.

This is the main result of the paper.
\begin{theoremA} 
Let $n,m\in\{2,3,\dots\}\cup\{\infty\}$. If there is an isomorphism of abstract groups
$\Aut(\On_n)\cong\Aut(\On_m)$, then $n=m$.
\end{theoremA}
We end this introduction with a brief description of the strategy of the proof:
\begin{enumerate}[label=(\roman*)]
\item the subgroup $\Inn(\On_n)$ of inner automorphisms is isomorphic to
$\PU(\On_n)$ 
and this group is simple (Proposition~\ref{prop:PUsimple});
\item every nontrivial normal subgroup of $\Aut(\On_n)$ contains $\Inn(\On_n)$
(Corollary~\ref{cor:minimal}). Hence $\Inn(\On_n)$ is the unique minimal normal subgroup of
$\Aut(\On_n)$, and it is preserved by every abstract isomorphism.
\item the number $\cc$ of conjugacy classes of elements $g$ with $g^3=1$ in $\PU(\On_n)$
depends only on the pair $(K_0(\On_n),[1])$; it is finite if and only if $n<\infty$, and in
that case it is a strictly increasing function of $n$ (Theorem~\ref{thm:count}).
\end{enumerate}

\section{Preliminaries and notation}\label{sec:prelim}

Throughout the paper we use the following notation.
\subsection{Notation}
All C$^*$-algebras considered are unital. For a C$^*$-algebra $A$:
\begin{itemize}
\item $\Aut(A)$ is the group of $*$-automorphisms of $A$;
\item $\U(A)$ is the unitary group and $\U_0(A)$ its connected component of the identity
(norm topology);
\item for $u\in\U(A)$, $\Ad_u(a)=uau^*$, and $\Inn(A)=\{\Ad_u: u\in\U(A)\}$;
\item $\T=\{\lambda 1:|\lambda|=1\}\subseteq\U(A)$ and $\PU(A)=\U(A)/\T$;
\item $[a,b]:=ab-ba$, and $[A,A]$ is the \emph{algebraic} linear span of additive commutators;
\item for a group $G$ and $x,y\in G$, $(x,y):=xyx^{-1}y^{-1}$, and $(G,G)$ is the subgroup
generated by these commutators;
\item for projections $p,q\in A$, we write $p\sim q$ (Murray--von Neumann equivalence) if
there is a partial isometry $v\in A$ with $v^*v=p$ and $vv^*=q$, and $p\lesssim q$
(subequivalence) if there is a partial isometry $v\in A$ with $v^*v=p$ and $vv^*\le q$,
i.e.\ if $p\sim p'$ for some projection $p'\le q$; a projection $p$ is called
\emph{infinite} if $p\sim p'$ for some projection $p'<p$.
\end{itemize}
A unital C$^*$-algebra is called \emph{infinite} 
if there is $x\in A$ with $x^*x=1$ and $xx^*\neq1$.

\subsection{Cuntz algebras and purely infinite C\texorpdfstring{$^*$}{*}-algebras}\label{ss:cuntz}
For $2\le n<\infty$, $\On_n$ is the universal C$^*$-algebra generated by isometries
$s_1,\dots,s_n$ with $\sum_js_js_j^*=1$, and $\On_\infty$ is the universal C$^*$-algebra
generated by a sequence of isometries $s_1,s_2,\dots$ with mutually orthogonal range
projections. When they were introduced in \cite{Cu77}, the algebras $\On_n$ provided the first explicit examples of separable, simple, infinite C$^*$-algebras. For every $2\le n\le\infty$, $\On_n$ is
unital, simple \cite{Cu77} and purely infinite \cite[Proposition~1.6, p.~186]{Cu81}. Since
$s_1^*s_1=1$ and $s_1s_1^*\neq1$, $\On_n$ is infinite, and $s_1s_1^*$ is a projection different
from $0$ and $1$.
The $K$-theory of $\On_n$ was computed
by Cuntz \cite[\S3]{Cu81}: for $2\le n<\infty$ one has $K_0(\On_n)\cong\Z/(n-1)$, with
$[1]\mapsto1$, while $K_0(\On_\infty)\cong\Z$, with $[1]\mapsto1$; moreover $K_1(\On_n)=0$ for
every $n$. 

We shall use the following properties of purely infinite simple C$^*$-algebras.

\begin{proposition}[Cuntz \cite{Cu81}]\label{prop:pi}
Let $A$ be unital, simple and purely infinite. Then:
\begin{enumerate}[label=(\alph*)]
\item every nonzero projection $p$ is infinite: there is $p'<p$ with $p'\sim p$
\cite[p.~187]{Cu81};
\item if $p,q$ are projections and $q\neq0$, then $p\lesssim q$ (by (a) and
\cite[Proposition~1.5 and the subsequent Remark, p.~186]{Cu81});
\item $K_0(A)=\{[p]: p\in A \text{ a nonzero projection}\}$
\cite[Theorem~1.4 and p.~187]{Cu81};
\item if $p,q$ are nonzero projections with $[p]=[q]$ in $K_0(A)$, then $p\sim q$
\cite[Theorem~1.4, pp.~184--186]{Cu81};
\item $\U(A)/\U_0(A)\cong K_1(A)$ \cite[Theorem~1.9, p.~187]{Cu81}.
\end{enumerate}
\end{proposition}

\subsection{Commutators and normal subgroups of the unitary group}
The following results of de la Harpe--Skandalis, of Robert and of Chand--Robert are the main
external ingredients of the proof.

\begin{theorem}[{\cite[Appendice, Proposition, p.~200]{HS84}}]\label{thm:HSadd}
In an infinite simple unital C$^*$-algebra $A$, every element is a sum of two additive
commutators. In particular $[A,A]=A$.
\end{theorem}

\begin{theorem}[{\cite[Theorem~6.2, p.~309]{Rob}}]\label{thm:Rob62}
For every C$^*$-algebra $A$, the group $(\U_0(A),\U_0(A))$ coincides with the set of elements
$e^{ib_1}\cdots e^{ib_k}$ with $b_1,\dots,b_k$ selfadjoint and $\sum_{i}b_i\in[A,A]$.
\end{theorem}

\begin{theorem}[{\cite[Theorem~A]{CR23}}]\label{thm:CR}
Let $A$ be a simple unital C$^*$-algebra. Then the group $(\U_0(A),\U_0(A))$ is simple modulo
its center.
\end{theorem}

In \cite{Rob}, $[X,Y]$ denotes the linear span (not its closure) of the commutators $[x,y]$,
$x\in X$, $y\in Y$, consistently with our notation. Perfectness of $\U_0(A)$ for
$A$ infinite, simple and unital is stated in \cite[Proposition~7.7, p.~200]{HS84} without a
written proof (the authors indicate that it follows by a slight modification of the proofs of
\cite[Propositions~7.1 and~7.5]{HS84}); for completeness, we deduce it from
Theorems~\ref{thm:HSadd} and~\ref{thm:Rob62} (see Proposition~\ref{prop:perfect}).

\section{Elementary lemmas}

The results in this section are elementary and well known; since we could not find a convenient reference for all of them, we include short proofs for the reader's convenience.
\begin{lemma}\label{lem:center}
Let $A$ be a simple unital C$^*$-algebra. Then:
\begin{enumerate}[label=(\alph*)]
\item the center of $A$ is $\C1$;
\item the center of the group $\U(A)$ is $\T$;
\item $u\mapsto\Ad_u$ induces an isomorphism $\PU(A)\cong\Inn(A)$;
\item $\Inn(A)$ is normal in $\Aut(A)$.
\end{enumerate}
\end{lemma}

\begin{proof}
(a) Let $z$ be central and $\lambda\in\sigma(z)$. The element $z-\lambda$ is central and not
invertible, so $J=A(z-\lambda)$ is a two-sided ideal not containing $1$: if $1=a(z-\lambda)$, then
also $(z-\lambda)a=a(z-\lambda)=1$ and $z-\lambda$ would be invertible. A proper ideal of a unital
Banach algebra does not meet the open set of invertibles, so $\overline{J}$ is also proper. By
simplicity $\overline J=0$, hence $z=\lambda$.

(b) A unitary that is central in the group $\U(A)$ commutes with all unitaries; these span $A$
linearly \cite[Theorem~4.1.7]{KR83}, so it is central in $A$ and (a) applies.

(c) The map $u\mapsto\Ad_u$ is a surjective homomorphism $\U(A)\to\Inn(A)$, and
$\Ad_u=\mathrm{id}$ if and only if $u$ is central in $A$, i.e.\ $u\in\T$ by (a).

(d) For $\alpha\in\Aut(A)$ we have $\alpha\circ\Ad_u\circ\alpha^{-1}=\Ad_{\alpha(u)}$.
\end{proof}

\begin{lemma}\label{lem:exponentials}
For every unital C$^*$-algebra $A$, $\U_0(A)$ is generated by $\{e^{ib}: b=b^*\in A\}$.
\end{lemma}

\begin{proof}
This is the unitary analogue of \cite[Proposition~4.3.2, p.~81]{WO93}, and the proof is the
same; we include it for completeness.
Let $E$ be the subgroup generated by the exponentials; it is contained in $\U_0(A)$ because
$t\mapsto e^{itb}$ is a path from $1$. If $u\in\U(A)$ and $\|u-1\|<2$, then $-1\notin\sigma(u)$:
otherwise $-2\in\sigma(u-1)$, and $2\le r(u-1)\le\|u-1\|$. Since
$\sigma(u)\subseteq\T\setminus\{-1\}$, the principal branch $\operatorname{Log}$ is continuous on
$\sigma(u)$ and, by continuous functional calculus, $u=e^{ib}$ with
$b=-i\operatorname{Log}(u)$ selfadjoint. Hence $E$ contains a neighbourhood of $1$ in $\U(A)$;
since left multiplication by an element of $E$ is a homeomorphism of $\U(A)$ mapping $E$ onto
itself, $E$ is open. An open subgroup is also closed, since its complement is a union of open
cosets. Since $\U_0(A)$ is connected, $E=\U_0(A)$.
\end{proof}
The next lemma shows that every nontrivial normal subgroup of $\Aut(A)$ contains a
nontrivial inner automorphism.
\begin{lemma}\label{lem:B}
Let $A$ be a simple unital C$^*$-algebra and let $H\neq\{\mathrm{id}\}$ be a normal subgroup of
$\Aut(A)$. Then $H\cap\Inn(A)\neq\{\mathrm{id}\}$.
\end{lemma}

\begin{proof}
Let $\alpha\in H$, $\alpha\neq\mathrm{id}$. For every $u\in\U(A)$, the element
$\Ad_u\,\alpha\,\Ad_{u^*}\,\alpha^{-1}$ belongs to $H$, because $H$ is normal, and
\[
\Ad_u\circ(\alpha\circ\Ad_{u^*}\circ\alpha^{-1})=\Ad_u\circ\Ad_{\alpha(u^*)}=\Ad_{u\alpha(u)^*}\in\Inn(A).
\]
It therefore suffices to find $u$ with $\Ad_{u\alpha(u)^*}\neq\mathrm{id}$, i.e., by
Lemma~\ref{lem:center}(c), with $u\alpha(u)^*\notin\T$.

Suppose, for a contradiction, that for every $u\in\U(A)$ there is $\lambda(u)\in\T$ with
$\alpha(u)=\lambda(u)u$. Fix $h=h^*\in A$, set $u_t=e^{ith}$ for $t\in\R$, and define
$\chi(t)=\lambda(u_t)$. The function $t\mapsto\chi(t)1=\alpha(u_t)u_t^*$ is continuous, because
$t\mapsto u_t$ is norm continuous and $\alpha$ is isometric. It is also a homomorphism
$\R\to\T$: since $\alpha$ is multiplicative and $u_{s+t}=u_su_t$, we get
$\chi(s+t)u_{s+t}=\alpha(u_{s+t})=\alpha(u_s)\alpha(u_t)=\chi(s)\chi(t)u_su_t$, hence
$\chi(s+t)=\chi(s)\chi(t)$. Every continuous homomorphism $\R\to\T$ is of the form
$t\mapsto e^{ict}$ for some $c\in\R$; thus $\chi(t)=e^{ict}$, and
\[
e^{it\alpha(h)}=\alpha(e^{ith})=e^{ict}e^{ith}=e^{it(h+c)}\qquad(t\in\R).
\]
Differentiating at $t=0$ gives $\alpha(h)=h+c$. A $*$-automorphism preserves the spectrum, so
$\sigma(h)=\sigma(h)+c$; comparing the maxima of these nonempty compact subsets of $\R$ gives
$c=0$. Thus $\alpha(h)=h$ for every selfadjoint $h$, and $\alpha=\mathrm{id}$: a contradiction.
\end{proof}

\section{Simplicity of \texorpdfstring{$\PU(\On_n)$}{PU(O\_n)}}
In this section we establish the properties of the unitary and projective unitary groups of
the Cuntz algebras that we need, namely perfectness and simplicity, and deduce that
$\Inn(\On_n)$ is the unique minimal normal subgroup of $\Aut(\On_n)$.
\begin{proposition}\label{prop:perfect}
For $2\le n\le\infty$ we have $\U(\On_n)=\U_0(\On_n)$ and
$\U(\On_n)=(\U(\On_n),\U(\On_n))$.
\end{proposition}

\begin{proof}
Recall that $\On_n$ is unital, simple, infinite and purely infinite, and that
$K_1(\On_n)=0$. The first equality follows from Proposition~\ref{prop:pi}(e), which gives
$\U(\On_n)/\U_0(\On_n)\cong K_1(\On_n)=0$.

For the second, Theorem~\ref{thm:HSadd} gives $[\On_n,\On_n]=\On_n$. By Theorem~\ref{thm:Rob62}, every product
$e^{ib_1}\cdots e^{ib_k}$ with $b_i$ selfadjoint therefore belongs to
$(\U_0(\On_n),\U_0(\On_n))$, because the condition $\sum_i b_i\in[\On_n,\On_n]$ is always
satisfied. By Lemma~\ref{lem:exponentials} these products exhaust $\U_0(\On_n)$.
\end{proof}

\begin{proposition}[Chand--Robert \cite{CR23}]\label{prop:PUsimple}
For $2\le n\le\infty$, the group $\PU(\On_n)$ is simple (as an abstract group).
\end{proposition}

\begin{proof}
By Proposition~\ref{prop:perfect}, $\U(\On_n)=\U_0(\On_n)=(\U_0(\On_n),\U_0(\On_n))$, and its
center is $\T$ by Lemma~\ref{lem:center}(b). Hence Theorem~\ref{thm:CR} shows that $\PU(\On_n)=\U(\On_n)/\T$ is simple.
\end{proof}

\begin{corollary}\label{cor:minimal}
For $2\le n\le\infty$, every nontrivial normal subgroup of $\Aut(\On_n)$ contains
$\Inn(\On_n)$. In particular $\Inn(\On_n)$ is the unique minimal normal subgroup of
$\Aut(\On_n)$, and every group isomorphism $\varphi:\Aut(\On_n)\to\Aut(\On_m)$ satisfies
$\varphi(\Inn(\On_n))=\Inn(\On_m)$.
\end{corollary}

\begin{proof}
Let $H$ be normal and nontrivial. By Lemma~\ref{lem:B}, $H\cap\Inn(\On_n)$ is a nontrivial
subgroup of $\Inn(\On_n)$, normal in $\Inn(\On_n)$. By Lemma~\ref{lem:center}(c) and
Proposition~\ref{prop:PUsimple}, $\Inn(\On_n)$ is simple, so $H\cap\Inn(\On_n)=\Inn(\On_n)$,
i.e.\ $\Inn(\On_n)\subseteq H$. Since $\Inn(\On_n)$ is itself normal
(Lemma~\ref{lem:center}(d)) and nontrivial, it is the unique minimal normal subgroup. An
isomorphism maps minimal normal subgroups to minimal normal subgroups, which gives the last
assertion.
\end{proof}

\begin{remark}\label{rem:center}
The center of $\Aut(\On_n)$ is trivial. Indeed, the center is a normal subgroup; if it were
nontrivial, by Corollary~\ref{cor:minimal} it would contain $\Inn(\On_n)\cong\PU(\On_n)$, which
would then be abelian. But $\PU(\On_n)$ is simple and infinite (it contains the images of
$e^{itp}$, $t\in[0,2\pi)$, for any nontrivial projection $p$), hence not abelian, since a simple
abelian group is cyclic of prime order. This also follows directly from the argument in the
proof of Lemma~\ref{lem:B}, applied to a central $\alpha$, for any simple unital
C$^*$-algebra.

This answers item~4 of \cite[Question~4.28]{ACR21} for $\Aut(\On_n)$.
\end{remark}

\section{An invariant of \texorpdfstring{$\PU(A)$}{PU(A)} and proof of Theorem~A}

For a group $G$ we denote by $\cc(G)\in\{0,1,2,\dots\}\cup\{\infty\}$ the number of conjugacy
classes of elements $g\in G$ with $g^3=1$ (identity included). It is an invariant of the
isomorphism class of the abstract group $G$.

\begin{lemma}\label{lem:split}
Let $A$ be unital, simple and purely infinite, let $q\in A$ be a nonzero projection and let
$y_1,\dots,y_k\in K_0(A)$, $k\ge2$, with $\sum_j y_j=[q]$. Then there are pairwise orthogonal
nonzero projections $p_1,\dots,p_k$ with $\sum_jp_j=q$ and $[p_j]=y_j$ for every $j$.
\end{lemma}

\begin{proof}
Case $k=2$. By Proposition~\ref{prop:pi}(a) there is a projection $a<q$ with $a\sim q$; set
$b=q-a$, a nonzero projection orthogonal to $a$. Again by Proposition~\ref{prop:pi}(a), there is a
projection $a'<a$ with $a'\sim a$; note that $a'\neq0$, since $a'\sim a\sim q\neq0$, and
$a-a'\neq0$. By Proposition~\ref{prop:pi}(c) there is a nonzero projection $g$ with $[g]=y_1-[b]$, and
by Proposition~\ref{prop:pi}(b) there is a projection $g'\le a'$ with $g'\sim g$, so that $[g']=[g]$.

Since $g'\le a'\le a$ and $b\perp a$, the projections $g'$ and $b$ are orthogonal, and
$a-g'$ is a projection. Set
\[
p_1=g'+b,\qquad p_2=q-p_1=(a+b)-(g'+b)=a-g'.
\]
Then $p_1,p_2$ are orthogonal projections with $p_1+p_2=q$. Moreover $p_1\ge b\neq0$ and
$p_2=a-g'\ge a-a'\neq0$, so both are nonzero. Finally
$[p_1]=[g']+[b]=[g]+[b]=y_1$ and $[p_2]=[q]-[p_1]=[q]-y_1=y_2$.

Case $k\ge3$. Apply the case $k=2$ to the classes $y_1$ and $y_2+\dots+y_k$, whose sum is
$[q]$: this gives orthogonal nonzero projections $p_1$ and $r=q-p_1$ with $[p_1]=y_1$ and
$[r]=y_2+\dots+y_k$. Now apply the statement for $k-1$ to the nonzero projection $r$ and the
classes $y_2,\dots,y_k$; this yields orthogonal nonzero projections $p_2,\dots,p_k$ with sum
$r$ and $[p_j]=y_j$, which completes the induction.
\end{proof}

Fix $\omega=e^{2\pi i/3}$, so that $1,\omega,\omega^2$ are the cube roots of unity, and take
indices in $\Z/3$. For an abelian group $K$ and $e\in K$, let
\[
\Part(K,e)=\Big\{(S,(x_j)_{j\in S}) : \emptyset\neq S\subseteq\Z/3,\ x_j\in K,\
\textstyle\sum_{j\in S}x_j=e\Big\},
\]
with the action of $\Z/3$ by shifting indices: $r\cdot(S,(x_j))=(S+r,(x_{j-r})_{j\in S+r})$.
The notation refers to partitions of the unit into three pieces: an element of
$\Part(K_0(A),[1])$ records which of three orthogonal projections with sum $1$ are nonzero
(the set $S$) and their classes in $K_0(A)$ (the elements $x_j$). We call the elements of
$\Part(K,e)$ \emph{configurations}.

\begin{proposition}\label{prop:bijection}
Let $A$ be unital, simple and purely infinite. Then $\cc(\PU(A))$ equals the number of orbits of
the action of $\Z/3$ on $\Part(K_0(A),[1])$.
\end{proposition}

\begin{proof}
\emph{Normalization.} Let $g=\pi(u)$ with $g^3=1$, i.e.\ $u^3=\lambda\in\T$. Choosing $\mu\in\T$
with $\mu^3=\bar\lambda$ and replacing $u$ by $\mu u$ we get $u^3=1$. Such a representative is
not unique: since $(\zeta u)^3=\zeta^3u^3$ for $\zeta\in\T$, the representatives of $g$ whose
cube is $1$ are exactly $u$, $\omega u$ and $\omega^2u$. By the spectral mapping theorem every
$z\in\sigma(u)$ satisfies $z^3=1$, so $u$ is a normal element with
$\sigma(u)\subseteq\{1,\omega,\omega^2\}$, and continuous functional calculus gives the spectral
projections $p_j=\chi_{\{\omega^j\}}(u)\in A$, pairwise orthogonal, with $\sum_jp_j=1$ and
$u=\sum_j\omega^jp_j$. Conversely, every triple of orthogonal projections with sum $1$ defines in
this way a unitary with $u^3=1$. Replacing $u$ by $\omega u$ shifts the indices of the triple.

\emph{Conjugacy.} Let $u,v$ with $u^3=v^3=1$ and $w\in\U(A)$. If
$\pi(w)\pi(u)\pi(w)^{-1}=\pi(v)$, then $wuw^*=cv$ with $c\in\T$, and cubing gives $c^3=1$, i.e.
$c=\omega^r$. Therefore the conjugacy classes in question correspond to the triples
$(p_0,p_1,p_2)$ of orthogonal projections with sum $1$, modulo simultaneous unitary equivalence
($p_j\mapsto wp_jw^*$) and shifts of the indices.

\emph{Complete invariant.} To a triple $\mathbf p=(p_0,p_1,p_2)$ of orthogonal projections
with sum $1$ we associate
\[
\tau(\mathbf p)=\big(S,([p_j])_{j\in S}\big)\in\Part(K_0(A),[1]),\qquad S=\{j:p_j\neq0\}.
\]
Clearly $\tau$ is invariant under unitary equivalence and equivariant for shifts. If
$\mathbf q=(q_0,q_1,q_2)$ is another such triple with $\tau(\mathbf p)=\tau(\mathbf q)$, by
Proposition~\ref{prop:pi}(d) there are partial isometries $v_j$ with $v_j^*v_j=p_j$ and $v_jv_j^*=q_j$
(with $v_j=0$ if $p_j=q_j=0$). Then $w=\sum_jv_j$ satisfies $w^*w=\sum_jp_j=1$,
$ww^*=\sum_jq_j=1$ and $wp_jw^*=q_j$. Hence $\tau$ induces an injective map from the set of
classes of triples to $\Part(K_0(A),[1])$, equivariant for $\Z/3$.

\emph{Surjectivity.} If $|S|=1$, the condition $\sum x_j=[1]$ forces $x_j=[1]$, realized by
$p_j=1$. If $|S|\ge2$, the configuration is realized by Lemma~\ref{lem:split} with $q=1$.

It follows that the conjugacy classes in question are in bijection with the $\Z/3$-orbits on
$\Part(K_0(A),[1])$.
\end{proof}

\begin{theorem}\label{thm:count}
For $2\le n<\infty$, with $N=n-1$,
\[
\cc(\PU(\On_n))=
\begin{cases}
\dfrac{N^2+3N+5}{3} & \text{if } 3\nmid N,\\[3mm]
\dfrac{N^2+3N+3}{3} & \text{if } 3\mid N,
\end{cases}
\]
and this quantity is a strictly increasing function of $N$. Moreover
$\cc(\PU(\On_\infty))=\infty$.
\end{theorem}

\begin{proof}
By Proposition~\ref{prop:bijection}, $\cc(\PU(\On_n))$ is the number of $\Z/3$-orbits on
$\Part(K_0(\On_n),[1])$.

Let $n<\infty$. Then $(K_0(\On_n),[1])\cong(\Z/N,1)$, and we count the configurations in
$\Part(\Z/N,1)$:
\begin{itemize}
\item with $|S|=1$ there are $3$ (one for each $S$, with $x=1$);
\item with $|S|=2$ there are $3N$ (three choices of $S$, one free value and the other
determined);
\item with $|S|=3$ there are $N^2$ (two free values).
\end{itemize}
Thus $|\Part(\Z/N,1)|=N^2+3N+3$. A nontrivial shift fixes a configuration only if $S=\Z/3$ and
$x_0=x_1=x_2=x$ with $3x=1$ in $\Z/N$; such an $x$ exists (and is unique) if and only if
$\gcd(3,N)=1$. Let $\varepsilon(N)=1$ if $3\nmid N$ and $\varepsilon(N)=0$ otherwise. By
Burnside's lemma the number of orbits is
\[
\cc=\frac{(N^2+3N+3)+2\varepsilon(N)}{3},
\]
which is the formula in the statement. Moreover
\[
\cc(N+1)-\cc(N)=\frac{2N+4+2\big(\varepsilon(N+1)-\varepsilon(N)\big)}{3}\ \ge\ \frac{2N+2}{3}>0.
\]

For $n=\infty$ we have $(K_0(\On_\infty),[1])\cong(\Z,1)$. There are infinitely many
configurations with $S=\Z/3$ ($x_0,x_1\in\Z$ arbitrary), and every orbit has at most $3$
elements, so there are infinitely many orbits.
\end{proof}


We are finally in a position to prove the main theorem.
\begin{proof}[Proof of Theorem A]
Let $\varphi:\Aut(\On_n)\to\Aut(\On_m)$ be a group isomorphism. By
Corollary~\ref{cor:minimal}, $\varphi$ restricts to an isomorphism
$\Inn(\On_n)\cong\Inn(\On_m)$, hence, by Lemma~\ref{lem:center}(c), to an isomorphism
$\PU(\On_n)\cong\PU(\On_m)$. In particular $\cc(\PU(\On_n))=\cc(\PU(\On_m))$.

By Theorem~\ref{thm:count}, this number is infinite if and only if the index is $\infty$. So
either $n=m=\infty$, or $n,m<\infty$, and in that case strict monotonicity of the formula gives
$n-1=m-1$. In both cases $n=m$.
\end{proof}

\begin{remark}
The proof uses only that $\On_n$ is unital, simple, purely infinite and has $K_1=0$. For every
C$^*$-algebra $A$ with these properties, the arguments above show that $\Inn(A)\cong\PU(A)$ is
characteristic in $\Aut(A)$ as an abstract group and that $\cc(\PU(A))$ equals the number of
$\Z/3$-orbits on $\Part(K_0(A),[1])$.
\end{remark}


\end{document}